\documentclass[11pt,a4paper,reqno]{amsart}
\usepackage{iftex}
\ifPDFTeX
  \usepackage[T1]{fontenc}
  \usepackage[utf8]{inputenc}
\fi
\usepackage{lmodern}
\usepackage{amsmath,amssymb}
\usepackage[hmargin=24mm,vmargin=22mm]{geometry}
\usepackage{enumitem}
\usepackage{microtype}
\usepackage[hidelinks]{hyperref}
\hypersetup{
  pdftitle={Testing integer tilings by counting residues},
  pdfauthor={Wenchuan Hu, Chunlin Li, Chao Wang, Erxiao Wang, Jie Wu, and Fuhai Zhu}
}
\setlist[enumerate]{label=\textup{(\roman*)},itemsep=.3em,topsep=.4em,leftmargin=2em}
\theoremstyle{plain}
\newtheorem{theorem}{Theorem}[section]
\newtheorem{corollary}[theorem]{Corollary}
\newtheorem{lemma}[theorem]{Lemma}
\newtheorem{proposition}[theorem]{Proposition}
\theoremstyle{definition}
\newtheorem{example}[theorem]{Example}
\numberwithin{equation}{section}

\title[Testing integer tilings by counting residues]{Testing integer tilings by counting residues}
\author{Wenchuan Hu}
\address{Wenchuan Hu, Sichuan University, China}
\email{wenchuan@scu.edu.cn}
\author{Chunlin Li}
\address{Chunlin Li, Zhejiang Normal University, China}
\email{chunlinli@zjnu.edu.cn}
\author{Chao Wang}
\address{Chao Wang, Nankai University, China}
\email{wangchao@nankai.edu.cn}
\author{Erxiao Wang}
\address{Erxiao Wang, Zhejiang Normal University, China}
\email{wang.eric@zjnu.edu.cn}
\thanks{Erxiao Wang is the corresponding author. His research was supported by the National Natural Science Foundation of China (NSFC-RGC 12361161603).}
\author{Jie Wu}
\address{Jie Wu, Zhejiang Normal University, China}
\email{wwwwwj@zjnu.edu.cn}
\author{Fuhai Zhu}
\address{Fuhai Zhu, Nanjing University, China}
\email{zhufuhai@nju.edu.cn}
\date{}

\newcommand{\code}[1]{{\footnotesize\ttfamily #1}}

\begin{document}
\begin{abstract}
We give a deterministic algorithm to decide whether a finite
nonempty set $A$ of integers tiles $\mathbb Z$ by translation.
For $m$ distinct integers of diameter $D$ given in $s$ bits, it uses
$O_\varepsilon(s+m^{1+\varepsilon}\log^2(D+2))$ bit operations
with schoolbook arithmetic, for every fixed $\varepsilon>0$.
We test the Coven--Meyerowitz conditions by counting pairs of
elements in the same residue class. For each prime $p\mid m$,
the $p$-adic valuations of the nonzero differences from $\min A$
leave at most $\lfloor\log_p m\rfloor$ prime powers to test.
Once the first condition holds, the M\"obius sums for all orders
in the second condition have $\tau(m^2)-1$ terms in total, where
$\tau$ counts divisors. For a tile we compute the least attainable
period $N$ and encode a complement in $O(1+\log N)$ bits, even
when $N$ is exponential in $s$. For a set of residues, one further
divisibility test decides cyclic tiling without factoring the modulus.
Both decisions belong to logspace-uniform~$\mathsf{TC}^0$.
\end{abstract}
\maketitle

\section{Introduction}

Let $A$ be a finite nonempty set of integers. We say that $A$
\emph{tiles} if there is a set $T\subset\mathbb Z$ such that every
integer has a unique representation $a+t$, $a\in A$, $t\in T$.
We write $A\oplus T=\mathbb Z$ and use the same convention in
$\mathbb Z_N=\mathbb Z/N\mathbb Z$. A positive integer $N$ is a
\emph{period} of this tiling if $T+N=T$.
Every such tiling is periodic. Newman's proof~\cite{Newman}
uses the fact that a finite window of $T$ determines the rest
of $T$ (see also~\cite[Lemma~1.2]{CM}). How hard is it to decide
whether a tiling exists when the elements of $A$ are given in binary?

Write $m=|A|$, $a_0=\min A$ and $D=\max A-a_0$. We use the mask
polynomial
\[
 A(x)=\sum_{a\in A}x^{a-a_0}
\]
and write $\Phi_d\mid A$ when the $d$th cyclotomic polynomial
divides $A(x)$. At a root of unity $\zeta$, normalization multiplies
$\sum_{a\in A}\zeta^a$ by the nonzero factor $\zeta^{-a_0}$.
It also preserves every complement, since
$(A-a_0)\oplus T=\mathbb Z-a_0=\mathbb Z$ whenever
$A\oplus T=\mathbb Z$, and conversely. Thus we may take $a_0=0$
after reading the input. Put
\[
 S_A=\{p^j:p\text{ prime},\ j\ge1,\ \Phi_{p^j}\mid A\},\qquad
 N_A=\operatorname{lcm}(S_A),\qquad
 \operatorname{lcm}(\varnothing)=1.
\]
Coven and Meyerowitz~\cite{CM} introduced the conditions
\begin{align*}
 \textup{(T1)}\qquad &m=\prod_{q\in S_A}\Phi_q(1),\\
 \textup{(T2)}\qquad &\Phi_{q_1\cdots q_k}\mid A
 \quad\text{if } k\ge1 \text{ and }q_1,\ldots,q_k\in S_A
 \text{ are powers of distinct primes.}
\end{align*}
They proved that the two conditions together suffice for tiling,
that \textup{(T1)} is necessary, and that \textup{(T2)} is necessary
when $m$ has at most two distinct prime factors
\cite[Theorems~A, B1 and~B2]{CM}. They left the general case open.
The resulting characterization was stated as a conjecture by
Konyagin and \L{}aba~\cite[Conjecture~1.3]{KonyaginLaba}.
The necessity of \textup{(T2)} for arbitrary $m$ was proved
independently in our preprint~\cite[Theorem~1.1]{T2} and by
Prajapati~\cite[Theorem~1]{Prajapati}.

Kolountzakis and Matolcsi~\cite[Theorems~2.1 and~3.1(5)]{KMAlgorithms}
gave algorithms for testing \textup{(T1)} and \textup{(T2)} in time
polynomial in $D$, and their local analogues in $\mathbb Z_M$ in
time polynomial in $M$. With the characterization now available for
all $m$, the cost of testing the two conditions gives a bound for
the decision problem. Both $D$ and $M$, however, can be exponential
in the length of a list of binary integers.

Even writing down one period of a complement may take exponential
time. For $A=\{0,2^h\}$ with $h\ge1$, one complement is
$\{0,\ldots,2^h-1\}\oplus 2^{h+1}\mathbb Z$. Every complement $T$
satisfies $T+2^h=\mathbb Z\setminus T$, so $2^{h+1}$ is a period.
If $n$ is any other period, then $\gcd(n,2^{h+1})$ is a period
and cannot divide $2^h$. Thus every period is a multiple of
$2^{h+1}$, and a single least period contains $2^h$ elements of $T$.
In general we seek the \emph{least attainable period}, the minimum
over all complements of $A$, and a description from which one can
recover individual elements.

We take as input the $m=|A|$ distinct elements of $A$ in arbitrary
order, written as signed binary integers. The total length $s$
includes delimiters, so $m\le s$. Section~\ref{sec:complexity}
accounts separately for the removal of repetitions.
Put $L=\lceil\log_2(D+2)\rceil$.
Let $r$ be the number of distinct prime divisors of $m$ and let
$\tau(n)$ denote the number of positive divisors of $n$.

\begin{theorem}\label{thm:decision}
A deterministic algorithm computes $S_A$ and decides whether $A$
tiles $\mathbb Z$ using
\begin{equation}\label{eq:fine}
 O\bigl(s+mL^2(\tau(m^2)+r\log m)\bigr)
\end{equation}
bit operations with schoolbook arithmetic. In particular, the cost
is $O_\varepsilon(s+m^{1+\varepsilon}L^2)$ for every fixed
$\varepsilon>0$. If $A$ tiles, the same bounds suffice to compute
its least attainable period $N_A$ and to encode, in
$O(1+\log N_A)$ bits, a set $B\subseteq\{0,\ldots,N_A-1\}$ with
\[
 A\oplus(B\oplus N_A\mathbb Z)=\mathbb Z.
\]
\end{theorem}

The only integer we factor is the cardinality $m\le s$. For a
cyclic group of large order $M$ we need just one further divisibility
test, even when the factorization of $M$ is unknown.

\begin{corollary}\label{cor:cyclic}
Let $M\ge1$ and $\varnothing\ne A\subseteq\{0,\ldots,M-1\}$.
Then
\begin{equation}\label{eq:cyclic}
 A\text{ tiles }\mathbb Z_M
 \quad\Longleftrightarrow\quad
 A\text{ tiles }\mathbb Z\ \text{ and }\ N_A\mid M.
\end{equation}
For an $\ell$-bit $M$, the decision, including a complement
description in the positive case, takes
\[
 O\bigl(s+mL^2(\tau(m^2)+r\log m)+\ell^2\bigr)
\]
bit operations, hence $O_\varepsilon(s+m^{1+\varepsilon}L^2+\ell^2)$
for every fixed $\varepsilon>0$.
\end{corollary}
\begin{proof}
A tiling of $\mathbb Z_M$ lifts to one of $\mathbb Z$ with
period $M$. Since $N_A$ divides every period of every tiling by
$A$~\cite[remarks following Lemma~2.1]{CM}, we have $N_A\mid M$.
Conversely, if $A$ tiles $\mathbb Z$ and $N_A\mid M$, then
$B\oplus N_A\mathbb Z$ from
Theorem~\ref{thm:decision} is $M$-periodic. Its reduction modulo
$M$ gives the complement
\[
 B_M=\{b\in\{0,\ldots,M-1\}:b\bmod N_A\in B\}
 \quad\text{in }\mathbb Z_M.
\]
The same description thus suffices for $B_M$. As the algorithm
of Theorem~\ref{thm:decision} writes $N_A$ in binary, it can
record its length. If the length exceeds $\ell$, then $N_A>M$.
Otherwise both operands have at most $\ell$ bits, so long division
tests $N_A\mid M$ in $O(\ell^2)$ bit operations.
\end{proof}

For an arbitrary list of integers representing a subset of
$\mathbb Z_M$, one first reduces modulo $M$ and removes repetitions.
The bound in Corollary~\ref{cor:cyclic} is for the resulting list
of distinct representatives.

The algorithm uses the same count at every order, namely the
number of ordered pairs in $A$ that agree modulo a given integer.
For a prime power, just the class containing zero lets us skip
long intervals of exponents (Section~\ref{sec:powers}). Once
\textup{(T1)} holds, $S_A$ specifies a candidate complement by
its free digits. We prove directly that \textup{(T2)} makes this
construction work. The only use of the general necessity theorem
is the converse implication from tiling to \textup{(T2)} in
Proposition~\ref{prop:product}. The algorithms for testing the two
conditions and constructing the complement when they hold are
independent of that implication.

For orders with several prime factors, M\"obius inversion produces
a sum whose length doubles with each additional prime. The key
to the bit bound is to count the terms over \emph{all} required
orders together. The same count will give a logspace-uniform
$\mathsf{TC}^0$ construction for both decisions
(Proposition~\ref{prop:tc}).

\section{Finding the prime powers}\label{sec:powers}

For a singleton, $S_A=\varnothing$, $N_A=1$, and $B=\{0\}$.
Suppose henceforth that $m>1$. We call the test for
$\Phi_{p^j}\mid A$ the test at level $j$ for the prime $p$.
Two features of the residue counts shorten the search. The first
tells us when to stop a scan in increasing order of $j$. The
second lets us pass directly to a short list of candidate levels,
even when the last successful level is very large.

For a positive integer $q$ let
\[
 c_q(r)=|\{a\in A:a\equiv r\pmod q\}|\qquad (0\le r<q),
 \qquad R_q(x)=\sum_{r=0}^{q-1}c_q(r)x^r.
\]
Thus $R_q$ is the remainder of $A(x)$ modulo $x^q-1$,
with multiplicities retained. Write $v_p$ for the $p$-adic
valuation. For each prime $p\mid m$ put
\[
 e_p=v_p(m),\qquad J_p=\{j\ge1:\Phi_{p^j}\mid A\},\qquad
 g_{p,k}=\gcd_{0\le r<p^k} c_{p^k}(r)\quad(k\ge0).
\]
In particular, $g_{p,0}=m$. The product of the distinct
prime-power cyclotomic factors divides $A(x)$. Since
$\Phi_{p^j}(x)=\sum_{i=0}^{p-1}x^{i p^{j-1}}$, each such factor
contributes $p$ at $x=1$. Thus only primes dividing $m$ can occur,
and $|J_p|\le e_p$. Hence
\begin{equation}\label{eq:t1}
 \textup{(T1)}\quad\Longleftrightarrow\quad
 |J_p|=e_p\quad\text{for every }p\mid m.
\end{equation}

To test divisibility without forming $R_q$ explicitly, count
ordered pairs in the same residue class,
\[
 V_A(q)=\sum_{r=0}^{q-1}c_q(r)^2
       =|\{(a,b)\in A^2:q\mid a-b\}|.
\]
In particular $V_A(1)=m^2$. Orthogonality of the characters of
$\mathbb Z_q$ gives
\begin{equation}\label{eq:orthogonality}
 \sum_{\zeta^q=1}|A(\zeta)|^2
 =\sum_{a,b\in A}\ \sum_{\zeta^q=1}\zeta^{a-b}
 =qV_A(q).
\end{equation}
For $P=p^{j-1}$ the nonprimitive $pP$th roots are exactly the
$P$th roots. Subtracting their contribution gives
\begin{equation}\label{eq:primeenergy}
 \sum_{\operatorname{ord}(\zeta)=p^j}|A(\zeta)|^2
 =P\bigl(pV_A(pP)-V_A(P)\bigr).
\end{equation}
The left side vanishes precisely when $\Phi_{p^j}\mid A$. We
can therefore test level $j$ by comparing two integers.

To see what equality means in each residue class, write
$c_{r,i}=c_{pP}(r+iP)$. Then $c_P(r)=\sum_{i=0}^{p-1}c_{r,i}$.
Expanding the square of this sum yields
\begin{equation}\label{eq:variance}
 pV_A(pP)-V_A(P)=
 \sum_{r=0}^{P-1}\ \sum_{0\le i<k<p}(c_{r,i}-c_{r,k})^2 .
\end{equation}
Consequently
\begin{equation}\label{eq:balance}
 j\in J_p\quad\Longleftrightarrow\quad
 c_{p^j}(r+i p^{j-1})=c_{p^j}(r)
 \quad(0\le i<p,\ 0\le r<p^{j-1}).
\end{equation}
In a scan through successive levels, the preceding level supplies
$V_A(P)$. The new counts give both $V_A(pP)$ and a stopping rule.

\begin{proposition}\label{prop:stop}
Fix a prime $p\mid m$. The index
$\sigma_p=\min\{k\ge0:p\nmid g_{p,k}\}$ exists, and
$J_p\subseteq\{1,\ldots,\sigma_p\}$. If $|J_p|=e_p$, then
\begin{equation}\label{eq:content}
 v_p(g_{p,k})=|\{j\in J_p:j>k\}|\qquad(k\ge0),
\end{equation}
so $\sigma_p=\max J_p$.
\end{proposition}
\begin{proof}
For $p^k>D$ all positive counts are one, so $\sigma_p$ exists.
Fix $k\ge0$ and split $J_p$ into $b$ indices at most $k$ and
$t$ indices greater than $k$. For $j>k$ we have
$\Phi_{p^j}(x)\equiv p\pmod{x^{p^k}-1}$. The product of the $t$
corresponding factors is monic and divides $A(x)$, so the
quotient $Q(x)$ belongs to $\mathbb Z[x]$. Reducing this
factorization modulo $x^{p^k}-1$ shows that $R_{p^k}$ is $p^t$
times the remainder of $Q$ modulo the same polynomial. Hence
$t\le v_p(g_{p,k})$, ruling out all higher levels as soon as
$p\nmid g_{p,k}$.

The product of the other $b$ factors divides both $A(x)$ and
$x^{p^k}-1$, hence also $R_{p^k}$. Being monic, it divides
$R_{p^k}/g_{p,k}$ in $\mathbb Z[x]$ by Gauss's lemma.
Evaluation at one gives $b+v_p(g_{p,k})\le e_p$. If $b+t=e_p$,
the two bounds give~\eqref{eq:content}.
\end{proof}

For the bit analysis we use an incremental version of this scan.
Starting with $P=1$, we maintain
$a=\rho+Pt$, $0\le\rho<P$, for each $a\in A$. At level $k$ we
have $P=p^{k-1}$. Writing $t=pt'+i$, $0\le i<p$, and sorting
the pairs $(\rho,i)$ gives the positive counts modulo $p^k$ as
run lengths. Their squares sum to $V_A(p^k)$, and a run length
prime to $p$ rules out all levels above $k$. We must still
test level $k$ itself by~\eqref{eq:primeenergy}. If the scan continues,
we replace $(\rho,t)$ by $(\rho+iP,t')$ and $P$ by $pP$.

The stopping index can exceed the last successful level when
\textup{(T1)} fails. For $A=\{0,1,4,7\}$ the counts modulo $2$
are $(2,2)$ and those modulo $4$ are $(2,1,0,1)$, giving
$\sigma_2=2$ and $J_2=\{1\}$.

Even an exact stopping rule can leave a long scan. For example,
if $A=\{0,1,2^h,2^h+1\}$ with $h\ge2$, then $J_2=\{1,h+1\}$
by~\eqref{eq:balance} and $\sigma_2=h+1$. At every level from
$1$ through $h$ the same two elements are congruent to zero.
This observation suggests looking first at the one class
containing zero, which is occupied at every level.

\begin{proposition}\label{prop:zero}
Fix a prime $p\mid m$ and let $z_j=c_{p^j}(0)$ for $j\ge0$. Then
\[
 J_p\subseteq K_p:=\{j\ge1:z_{j-1}=p z_j\},
 \qquad |K_p|\le\lfloor\log_p m\rfloor .
\]
The multiset of $v_p(a)$ for $a\in A\setminus\{0\}$ determines
$K_p$.
\end{proposition}
\begin{proof}
Apply~\eqref{eq:balance} at $r=0$. The nonincreasing sequence
$z_j$ starts at $m$, stays at least one, and drops by a factor
$p$ at each candidate. Moreover $z_{j-1}-z_j$ counts the nonzero
elements of valuation $j-1$. Thus only the jumps need be inspected.
\end{proof}

In the preceding example $K_2=\{1,h+1\}$, so only two levels
need testing, however large $h$ is. In general we sort the
valuations, start the count at $m$ and subtract the length of
each run in turn. A run of value $v$ gives the counts just
before and after level $v+1$, without forming any intervening
power. The resulting list still requires the full test
in~\eqref{eq:primeenergy}. For instance, take $A=\{0,1,3,4\}$
and $p=2$. Here $(z_0,z_1,z_2,z_3)=(4,2,2,1)$. Level $3$ is a
candidate but fails because $1$ and $5$ have different counts
modulo $8$.

Newman's criterion for sets of prime-power cardinality~\cite{Newman}
uses the valuations of pairwise differences. Here we use only
differences from a single element, the minimum, to select candidates
for each $p\mid m$, even when $m$ has several prime divisors.

Before either search we may reduce the diameter by removing a
common factor. If $g=\gcd\{a:a\in A\}$ and $A=gC$, put $v=v_p(g)$.
For $j\le v$ all elements are zero modulo $p^j$, so the test
fails. For $j>v$, raising a primitive $p^j$th root to the
$g$th power gives a root of order $p^{j-v}$. Since $A(x)=C(x^g)$,
\begin{equation}\label{eq:scale}
 S_A=\{p^{j+v_p(g)}:p^j\in S_C\}.
\end{equation}
Thus we may work at diameter $D/g$. Section~\ref{sec:trace}
shows that even the mixed test values are preserved.

\section{A complement specified by digits}\label{sec:complement}

Let $N=N_A>1$, since $N_A=1$ rules out \textup{(T1)} for $m>1$.
If $p^j\mid N$ and $j\notin J_p$, a complement modulo $N$ must
supply the factor $\Phi_{p^j}$ missing from $A(x)$. In the
$p$-primary coordinate we can supply it simply by letting the
digit in position $j-1$ vary freely. This is the digit construction
of~\cite[proof of Theorem~A]{CM} in Chinese remainder coordinates.
For its use in a given tiling, see~\cite[Section~3.1 and
Proposition~3.4]{LLmethods}.
For each prime $p\mid N$ put
\[
 h_p=\max J_p,\qquad q_p=p^{h_p},\qquad
 F_p=\{1,\ldots,h_p\}\setminus J_p.
\]
In the coordinate $\mathbb Z_{q_p}$, let the digits at positions
$j-1$ with $j\in F_p$ vary freely and set the remaining digits
equal to zero. This gives
\[
 \mathcal D_p=\left\{\sum_{j\in F_p}d_jp^{j-1}:0\le d_j<p,\
                          d_j\in\mathbb Z\right\},\qquad
 f_p(x)=\prod_{j\in F_p}\Phi_{p^j}(x).
\]
Uniqueness of base-$p$ expansion shows that $f_p$ is the mask of
$\mathcal D_p$, with $b_p=|\mathcal D_p|=p^{h_p-|J_p|}$.
For $F_p=\varnothing$ we have $\mathcal D_p=\{0\}$ and $f_p=1$.

Can we choose $N/m$ residues whose projection modulo each $q_p$
is uniform on $\mathcal D_p$? Each allowed residue would have
multiplicity $w_p=N/(mb_p)$. Since $N>1$, some prime $\ell$ divides
$N$, and the integrality of $b_\ell w_\ell=N/m$ forces $m\mid N$.
Thus each prime $p\mid m$ divides $N$, and
\[
 0\le v_p(w_p)=h_p-e_p-(h_p-|J_p|)=|J_p|-e_p\le0.
\]
Thus these projections require \textup{(T1)} by~\eqref{eq:t1}.
We assume \textup{(T1)} for the rest of this section.
Then $N=\prod_{p\mid m}q_p$ and $b_p=p^{h_p-e_p}$.
Hence $\prod_{p\mid m}b_p=N/m$ and $w_p=\prod_{\ell\mid m,\,\ell\ne p}b_\ell$,
where the products run over primes.

\begin{proposition}\label{prop:digits}
There is a unique polynomial $B(x)$ of degree less than $N$ with
coefficients in $\{0,1\}$ and the prescribed projections
\begin{equation}\label{eq:projections}
 B(x)\equiv w_p f_p(x)\pmod{x^{q_p}-1}\qquad(p\mid m).
\end{equation}
Its support is the set
\begin{equation}\label{eq:support}
 B=\{b\in\{0,\ldots,N-1\}:b\bmod q_p\in\mathcal D_p\text{ for every }p\mid m\},
 \qquad |B|=N/m.
\end{equation}
\end{proposition}
\begin{proof}
The Chinese remainder theorem (CRT) identifies $B$ with
$\prod_{p\mid m}\mathcal D_p$. Each $d_p\in\mathcal D_p$ occurs
in $w_p$ tuples, proving~\eqref{eq:projections}.
Conversely, every residue outside $\mathcal D_p$ has count zero,
so nonnegativity forces the support to lie in $B$. Evaluation at
one gives $w_pb_p=N/m$ nonzero coefficients, which exhaust $B$.
\end{proof}

In general the projections modulo $x^{q_p}-1$ do not determine
a binary mask modulo $x^N-1$. The least common multiple of the
polynomial moduli contains $x-1$ and the prime-power cyclotomic
factors of $x^N-1$, but misses every factor of mixed order. For
$N=6$, for instance, $1+x^5$ and $x^2+x^3$ agree modulo both
$x^2-1$ and $x^3-1$ and differ modulo $x^6-1$.
In Proposition~\ref{prop:digits}, the zeros in the prescribed
projections restrict the support to a product of exactly $B(1)$
residues. This is what forces uniqueness.

To recover the mixed-order values of this particular mask,
choose $1\le u_p<q_p$
with $u_p(N/q_p)\equiv1\pmod{q_p}$ and put
$\epsilon_p=u_p(N/q_p)$. Then
\begin{equation}\label{eq:mask}
 B(x)\equiv\prod_{p\mid m} f_p(x^{\epsilon_p})\pmod{x^N-1}.
\end{equation}
The factor $u_p$ makes $\epsilon_p$ one modulo $q_p$ and leaves it
zero modulo every other $q_\ell$. Thus $(d_p)\in\prod_{p\mid m}\mathcal D_p$
corresponds to $\sum_{p\mid m}\epsilon_p d_p\bmod N$.

It remains to determine when this candidate works. Put
$H_N(x)=1+x+\cdots+x^{N-1}$ and
\[
 \mathcal T=\left\{\prod_{p\mid m}p^{a_p}:
 a_p\in\{0\}\cup J_p\right\}\setminus\{1\}.
\]
These are precisely the orders in \textup{(T2)}. At the
corresponding roots of unity $B(x)$ does not vanish, so it is
$A(x)$ that must supply the zeros. We make this precise below.
Sums are counted with multiplicity, since elements of $A$ may
coincide modulo $N$.

\begin{proposition}\label{prop:product}
Assume \textup{(T1)} and let $P_N(x)$ be the remainder of
$A(x)B(x)$ modulo $x^N-1$. The following are equivalent.\nopagebreak
\begin{enumerate}
 \item $A$ tiles $\mathbb Z$.
 \item $A$ satisfies \textup{(T2)}.
 \item $P_N(x)=H_N(x)$.
 \item Each coefficient of $P_N(x)$ belongs to $\{0,1\}$.
\end{enumerate}
When they hold, $A\oplus(B\oplus N\mathbb Z)=\mathbb Z$.
\end{proposition}
\begin{proof}
For (i)$\Rightarrow$(ii) we invoke the necessity of \textup{(T2)}
proved in~\cite[Theorem~1.1]{T2} and~\cite[Theorem~1]{Prajapati}.
For the other implications we use the digits of $B$ directly.
For $1<d\mid N$ and $\zeta$ of order $d$, the CRT congruences
for $\epsilon_p$ give $\operatorname{ord}(\zeta^{\epsilon_p})
=p^{v_p(d)}$. Thus $f_p(\zeta^{\epsilon_p})=0$ exactly when
$v_p(d)\in F_p$. By~\eqref{eq:mask},
\begin{equation}\label{eq:profile}
 B(\zeta)\ne0\quad\Longleftrightarrow\quad d\in\mathcal T.
\end{equation}
Since $P_N(1)=m|B|=N$, condition \textup{(T2)} is equivalent
to agreement of $P_N$ and $H_N$ at all $N$th roots of unity.
Both have degree less than $N$, which proves (ii)$\Leftrightarrow$(iii).

The $N$ coefficients of $P_N$, including any zeros, count pairs
$(a,b)\in A\times B$ of each sum modulo $N$. Their sum is $N$,
so they are all in $\{0,1\}$ precisely when each is one.
This proves (iii)$\Leftrightarrow$(iv). Under (iii) each integer
$n$ determines a unique pair $(a,b)$ with $n\equiv a+b\pmod N$,
and then a unique integer $(n-a-b)/N$. This gives the asserted
tiling and proves (iii)$\Rightarrow$(i).
\end{proof}

\begin{example}\label{ex:sparse}
For $A=\{0,1,9,100104\}$ we have $m=4$, so only $p=2$ occurs.
As $100104=16\cdot6256+8$, the successive remainders are
\[
 R_2(x)=R_4(x)=R_8(x)=2(1+x),\qquad
 R_{16}(x)=1+x+x^8+x^9.
\]
The four residues modulo $16$ are the same as for the example
$\{0,1,2^h,2^h+1\}$ in Section~\ref{sec:powers} with $h=3$.
The count at zero first becomes odd at level $4$, so
\eqref{eq:balance} and Proposition~\ref{prop:stop} give
$J_2=\{1,4\}$, $S_A=\{2,16\}$ and $N_A=16$.
The two free digits give $B(x)=(1+x^2)(1+x^4)$, whence
\[
 R_{16}(x)B(x)=(1+x)(1+x^2)(1+x^4)(1+x^8)=H_{16}(x).
\]
Thus $A\oplus(\{0,2,4,6\}\oplus16\mathbb Z)=\mathbb Z$.
Replacing $100104$ by any $16t+8$ with $t\ge0$ an integer
leaves all four remainders and the complement unchanged.
\end{example}

For large $N$ we store the free positions in an $h_p$-bit vector
and keep $u_p$ in place of $\epsilon_p$. Since $h_p\le\log_2 q_p$
and $u_p<q_p$, the binary representation of $(p,h_p,F_p,u_p)$
uses $O(\log q_p)$ bits, including separators. Together with $N$
these records take $O(\log N)$ bits, as
$\sum_{p\mid m}\log q_p=\log N$.

Checking that the prescribed digits are zero gives a membership
test for any integer~$t$,
\begin{equation}\label{eq:query}
 t\in B\oplus N\mathbb Z
 \quad\Longleftrightarrow\quad
 t\bmod p^j<p^{j-1}\qquad(p^j\in S_A).
\end{equation}
Thus membership requires at most
$\sum_{p\mid m}e_p\le\log_2 m$ remainder tests under \textup{(T1)},
and we can reserve the inverses $u_p$ for retrieving elements.

To select one element, order the primes increasingly and write
$0\le k<N/m$ in mixed radix with bases $b_p$, the first varying
fastest. Expand each component in base $p$, placing its digits
in the free positions in increasing order, to get $d_p\in\mathcal D_p$.
The element of index $k$ is $\sum_p\epsilon_p d_p\bmod N$.
This orders the tuples of digits, so consecutive indices need
not give increasing residues. For $B_M$ we use successive blocks
$B+iN$, $0\le i<M/N$. In Example~\ref{ex:sparse}, shifting the
two binary digits of $k$ one place to the left gives $2k$ for
$0\le k<4$.

\section{Testing mixed orders by integer sums}\label{sec:trace}

Counting all $m|B|=N$ sums in Proposition~\ref{prop:product}(iv)
would require listing $B$. We can instead test each mixed order
$d\in\mathcal T$ on $A$ alone. In~\eqref{eq:primeenergy} we
removed the nonprimitive roots by a single subtraction. In
general they form the union, over $p\mid d$ prime, of the sets of
$(d/p)$th roots. Inclusion--exclusion over these sets gives the
following integer test.

Let $\mathcal P(d)$ be the set of primes dividing $d>1$,
$Q_d=d/\prod_{p\in\mathcal P(d)}p$, and
$p_J=\prod_{p\in J}p$ for $J\subseteq\mathcal P(d)$, with
$p_\varnothing=1$. Define the integer
\begin{equation}\label{eq:integer-test}
 \mathcal R_d(A)=
 \sum_{J\subseteq\mathcal P(d)}
 (-1)^{|\mathcal P(d)|-|J|}\,p_J\,V_A(Q_d p_J).
\end{equation}

\begin{lemma}\label{lem:trace}
For $d>1$,
\[
 Q_d\mathcal R_d(A)=
 \sum_{\substack{0\le u<d\\(u,d)=1}}
 \left|A(e^{2\pi i u/d})\right|^2.
\]
In particular $\mathcal R_d(A)\ge0$, with equality exactly when
$\Phi_d\mid A$.
\end{lemma}
\begin{proof}
Grouping the roots in~\eqref{eq:orthogonality} by their orders
expresses $qV_A(q)$ as the sum of the primitive-root contributions
over the divisors of $q$. M\"obius inversion therefore gives
\[
 \sum_{\operatorname{ord}(\zeta)=d}|A(\zeta)|^2
   =\sum_{q\mid d}\mu(d/q)\,qV_A(q)
   =Q_d\mathcal R_d(A).
\]
Indeed, the nonzero M\"obius coefficients occur precisely for
$q=Q_d p_J$, with $d/q$ the product of the primes outside $J$
in $\mathcal P(d)$. The sum of squares vanishes if and only if
$A$ vanishes at every primitive $d$th root.
\end{proof}

The normalization in~\eqref{eq:integer-test} also explains why
we can remove a common factor before testing mixed orders.
Write $\mathcal T_A$ for $\mathcal T$ to indicate the set.
For $A=gC$ as in~\eqref{eq:scale}, the map
$d\mapsto d'=d/\gcd(d,g)$ is a bijection from
$\mathcal T_A$ to $\mathcal T_C$ preserving the set of active
primes. For $q=Q_d p_J$ every active prime $p$ has exponent
at least $v_p(g)$ in $q$. Hence
$q/\gcd(q,g)=Q_{d'}p_J$. Since $q\mid g(a-b)$ if and only
if $q/\gcd(q,g)\mid a-b$, the corresponding terms agree, giving
\[
 \mathcal R_d(A)=\mathcal R_{d'}(C).
\]
In particular the algorithm may compute a nonzero sum on $C$
and report it at the corresponding order for $A$.

\begin{example}\label{ex:mixed}
Consider the two sets
\[
 A=\{0,1,2,4,5,6\},\qquad A'=\{0,1,2,12,13,14\}.
\]
The first is the example following Theorem~B1 in~\cite{CM}.
Both sets have the same residue counts modulo $3$ and modulo $8$.
Their masks are $\Phi_3\Phi_8$ and $\Phi_3\Phi_8\Phi_{24}$,
respectively. Thus they have the same prime-power orders
$\{3,8\}$ and the same candidate $B=\{0,3,9,18\}$ from
\eqref{eq:support}. In index order its elements are $0,9,18,3$,
corresponding to the residues $0,1,2,3$ modulo $8$ and $0$
modulo $3$. The only mixed order is $24$, for which
\[
 \mathcal R_{24}(A)=V_A(4)-2V_A(8)-3V_A(12)+6V_A(24).
\]
The counts give
\[
 \begin{array}{c|rrrr|r}
 E& V_E(4)&V_E(8)&V_E(12)&V_E(24)&\mathcal R_{24}(E)\\ \hline
 A  &12&6& 6&6&18\\
 A' &12&6&12&6& 0
 \end{array}
\]
so only $A'$ tiles. In the cyclic product for $A$, the pairs
$(0,0)$ and $(6,18)$ both contribute to the constant term.
For $A'$ the same complement gives $A'\oplus B=\mathbb Z_{24}$.
By Corollary~\ref{cor:cyclic}, $A'$ tiles $\mathbb Z_{48}$ with
complement $B\cup(B+24)$, but it does not tile $\mathbb Z_{36}$
even though $|A'|$ divides $36$.
\end{example}

The cost of~\eqref{eq:integer-test} depends on which orders
can occur. For a general sparse $f\in\mathbb Z[x]$ and an order
$d$ given in binary, Cheng, Tarasov, and Vyalyi~\cite{ChengTarasovVyalyi}
gave a deterministic polynomial-time test for $\Phi_d\mid f$ using
a tensor decomposition based on a partial factorization of $d$.
Balaji, Perifel, Shirmohammadi, and Worrell%
~\cite[Theorem~3]{BalajiPerifelShirmohammadiWorrell} obtained an
$\mathsf{NC}$ algorithm by working with a space of vanishing sums
whose ambient dimension is the number of terms of $f$.
To see the cost of direct M\"obius inversion in this setting,
let $d=p_1\cdots p_k$ be the product of the first $k$ primes.
Chebyshev's estimates give $p_k=O(k\log k)$, so
$k!\le d\le p_k^k$ implies $\log d=\Theta(k\log k)$.
Even given the factorization of $d$, expanding the sum
in~\eqref{eq:integer-test} produces $2^k$ terms, more than any
fixed power of the bit length of $d$ for large $k$.
If the question is whether \emph{some} $\Phi_d$ divides $f$,
Plaisted's reduction~\cite[Section~5]{Plaisted} gives
$\mathsf{NP}$-hardness, although Filaseta and
Schinzel~\cite{FilasetaSchinzel} gave a polynomial-time test for
a fixed number of terms.

For tiling, $A(1)=m$ limits both the primes and the number of
available exponents for each prime. Once $S_A$ is known we have
the full factorization of every order to be tested. More
importantly, we can bound the total number of summands in terms
of $m$ alone. Each $p\mid m$ may be omitted or assigned a level
in $J_p$. In the latter case the two choices for membership of
$p$ in $J$ give two exponents in the modulus $Q_d p_J$.

\begin{proposition}\label{prop:work}
Assume \textup{(T1)}. Counting repeated moduli with multiplicity,
the number of terms in~\eqref{eq:integer-test} over all orders
in $\mathcal T$, including prime powers, is
\begin{equation}\label{eq:work}
 \sum_{d\in\mathcal T}2^{|\mathcal P(d)|}
  =\prod_{p\mid m}(1+2e_p)-1=\tau(m^2)-1\le \tfrac32 m-1.
\end{equation}
The mixed tests use $O(m\tau(m^2))$ divisions and
$O(m\tau(m^2)\log m)$ comparisons.
\end{proposition}
\begin{proof}
Each prime contributes $1+2e_p$ choices, independently of the
others. Omitting every prime gives $d=1$, which we exclude.
The product is the divisor count for $m^2=\prod_p p^{2e_p}$.
For odd $p$ we have $1+2e_p\le 3^{e_p}\le p^{e_p}$.
For $p=2$ the bound $1+2e\le(3/2)2^e$ follows by induction
from $e=1$.

For $q>D$ the residues are distinct, so $V_A(q)=m$. Otherwise
we sort the $m$ residues and sum the squared run lengths.
The operation counts follow from~\eqref{eq:work}.
\end{proof}

The prime powers in $\mathcal T$ have already passed the test
in Section~\ref{sec:powers}. Subtracting their two terms apiece
leaves $\tau(m^2)-1-2\sum_{p\mid m}e_p$ terms for the mixed
orders, before any repeated moduli are combined. We use
$\tau(m^2)=O_\varepsilon(m^\varepsilon)$ to bound the sequential
running time and the explicit inequality $\tau(m^2)\le 3m/2$ to
reserve just two slots per input bit in the parallel construction.

\section{Bit complexity}\label{sec:complexity}

\begin{proof}[Proof of Theorem~\ref{thm:decision}]
We use schoolbook arithmetic and comparison sorting. A singleton
takes $O(s)$ time, so suppose $m>1$. Since $m\le D+1$, we have
$r\le\log_2 m\le L$.

For each input entry $a$, the current minimum $a_*$ satisfies
$|a_*|\le |a|+D$, as does the final minimum. Hence finding the
minimum and subtracting it from every entry costs
\[
 \sum_{a\in A}O\bigl(\log_2(|a|+2)+L\bigr)=O(s+mL)
\]
bit operations. Sorting the translated entries costs
$O(mL\log m)$. If the original list contains $n$ entries with
repetitions and has $s_0$ bits, translation, sorting and merging
equal entries cost $O(s_0+nL\log(2n))$ before the tests on the
$m$ distinct elements.

Trial division factors $m$ in $O(m\log^2m)$ bit operations.
The optional gcd reduction takes $O(mL^2)$ by the quadratic
bound for Euclid's algorithm~\cite[Chapter~4]{Shoup}. The offsets
$v_p(g)$ can be found by successive divisions in $O(rL^2)$.

\emph{Prime powers.}
Consider first the search of Proposition~\ref{prop:zero}. For
each $p\mid m$ we compute $v_p(a)$ for every nonzero translated
entry. Division by $p$ costs $O(L\log p)$ bit operations, and
each exact division removes at least $\lfloor\log_2 p\rfloor$
bits. The cost per entry is therefore $O(L^2)$, including the
last divisibility test. Since $v_p(a)\le\log_2 D<L$, sorting
these $O(\log(L+1))$-bit valuations and finding the runs costs
$O(m\log m\,\log(L+1))$ bit operations. Starting from $(m,pm)$,
we update $(z,pz)$ by subtracting $(1,p)$ per entry. Comparing
$z$ before each run with $pz$ after it gives $K_p$ in a further
$O(m\log m)$ bit operations.

For $j\in K_p$ some nonzero entry has valuation $j-1$, so
$p^{j-1}\le D$. We can form $p^{j-1}$ and $p^j$ by successive
multiplication by $p$ in $O(L^2)$ bit operations. At either
modulus, reducing the $m$ entries and sorting the residues costs
$O(mL^2)$, since a comparison costs $O(L)$ and $\log m=O(L)$.
The squared run lengths give~\eqref{eq:primeenergy} within the same
bound. With at most $\lfloor\log_p m\rfloor$ candidates for each
$p$, the total cost is $O(mrL^2\log m)$.

The incremental scan of Section~\ref{sec:powers} gives the same
schoolbook bound for a different reason. It visits at most
$1+\lfloor\log_p D\rfloor$ levels per prime, with $p^k\le pD$
throughout, but updating $(\rho,t)$ costs only $O(L\log m)$ per
entry. Sorting, updating and scanning the runs at one level
therefore cost $O(mL\log m)$ bit operations, including the
$O(\log^2 m)$ cost of squaring each run length. Summing over
$O(L)$ levels and $r$ primes gives $O(mrL^2\log m)$.
Both searches find all of $S_A$, even if~\eqref{eq:t1} fails.
After a gcd reduction, \eqref{eq:scale} restores at most $\log_2 m$
prime powers in $O(L^2\log m)$ bit operations.

\emph{Mixed orders.}
We reject if \textup{(T1)} fails, by~\cite[Theorem~B1]{CM}.
Otherwise we enumerate the orders $d$ by their
exponents and, for each $d$, sum over the subsets $J$ of its
active primes. By Proposition~\ref{prop:work} there are at most
$\tau(m^2)-1$ pairs $(d,J)$. An exponent index and a bit recording
membership in $J$ for each active prime suffice to specify a term.

To form $q=Q_d p_J$, we multiply the powers $p^{a_p}$ for $p\in J$ and
$p^{a_p-1}$ for the other active primes. We stop as soon as a
partial product exceeds $D$, since then $V_A(q)=m$. Each factor
is at most $pD$ by Proposition~\ref{prop:zero}, so even the last
multiplication uses $O(L)$-bit operands. The weight $p_J$ can be
computed independently. Thus the products cost $O(rL^2)$ per
term, and reduction and sorting cost $O(mL^2)$. In particular,
neither $d$ nor $N_A$ is needed in advance. Since $p_J\le m$ and
$V_A(q)\le m^2$, the absolute values of all terms sum to at
most $3m^4/2$ by~\eqref{eq:work}. Partial sums therefore have
$O(\log m)$ bits. By Lemma~\ref{lem:trace} these integer tests
decide \textup{(T2)} in $O(m\tau(m^2)L^2)$ bit operations.
By Proposition~\ref{prop:product} a failed mixed test now rules
out a tiling.

\emph{Output.}
If all tests pass, Proposition~\ref{prop:product} gives a tiling
of period $N=N_A$, minimal since $N_A$ divides every period
\cite[remarks following Lemma~2.1]{CM}. As \L{}aba and Zakharov~\cite[Section~4]{LabaZakharov}
observed, $N\le 2D$. Indeed, taking the largest power of each
prime in \textup{(T2)} gives $\Phi_N\mid A$.
If $N>2D$, the summands of $A(e^{2\pi i/N})$ would lie in an
open semicircle and could not sum to zero. The sets $\{0,2^h\}$
attain equality. Hence $N$, $N/q_p$ and $u_p$ have $O(L)$ bits.
Computing the powers, products, quotients and inverses costs
$O(rL^2)$ by extended Euclid~\cite[Theorem~4.4]{Shoup}.
The encoding of Section~\ref{sec:complement} takes $O(\log N)$
bits, hence $O(L)$.

Adding the costs gives~\eqref{eq:fine}. To obtain the second
bound, fix $\varepsilon>0$. If $p^\varepsilon\ge3$, then
$1+2e\le3^e\le p^{\varepsilon e}$. For each of the finitely many
smaller primes the ratios $(1+2e)/p^{\varepsilon e}$ are bounded
as $e$ varies. Multiplying over $p\mid m$ gives
$\tau(m^2)=O_\varepsilon(m^\varepsilon)$. Since
$r\log m=O(\log^2m)=O_\varepsilon(m^\varepsilon)$, the result
follows.
\end{proof}

The bound $N_A\le 2D$ requires more than \textup{(T1)}, as the
first set in Example~\ref{ex:mixed} has $D=6$ and $N_A=24$.
Even for a tile, the bound concerns the least attainable period.
Using Tijdeman's dilation theorem~\cite[Theorem~1]{Tijdeman},
Coven and Meyerowitz~\cite[Lemma~2.3]{CM} showed that one can
choose a period with the same prime divisors as $m$. This
restriction still allows much longer periods for individual
tilings. For every $0<\beta<3/2$, \L{}aba and
Zakharov~\cite[Theorem~2 and the subsequent discussion]{LabaZakharov}
constructed a tiling whose least period has precisely these prime
divisors and is at least $D^\beta$, although the same set also
tiles with period $m$.

For a tile with $m>1$, a membership query on a residue modulo $N$
takes $O(L^2\log m)$ bit operations by~\eqref{eq:query}. An arbitrary
signed $t$ of $b$ bits can first be reduced modulo $N$ in
$O((b+L)L)$ bit operations. To retrieve the element
of index $k$, $0\le k<N/m$, we extract the $r$ mixed-radix
components of $k$ by division. In each
coordinate base conversion and reinsertion of zeros cost
$O(L^2)$ by repeated division and multiplication by $p$.
The CRT sum therefore gives indexed access in $O(rL^2)$ bit
operations. For $B_M$ an additional $O(\ell^2)$ suffices to
handle the block index.

Although both searches give a quadratic bound in $L$ with
schoolbook arithmetic, skipping levels gives a nearly linear
bound in $L$ with fast arithmetic. On $\{0,1,2^h,2^h+1\}$, for
example, Proposition~\ref{prop:zero} reduces $h+1$ levels to
two. Using this search, we can decide integer tiling in
\[
 \widetilde O\bigl(s+mL\tau(m^2)\bigr)
\]
bit operations, where the tilde suppresses logarithmic factors
in the input length. To retain the gain from skipping levels we
must also avoid a long sequence of divisions by $p$. For $a>0$
the predicate $p^k\mid a$ is monotone in $k$, so binary search
on $[0,L]$ uses $O(\log(L+1))$ tests. We form each power by
repeated squaring, stopping if the required power exceeds $D$.
All operands then have $O(L)$ bits. With quasi-linear multiplication
and division~\cite{HarveyHoeven,BrentZimmermann}, this gives
$\widetilde O(L)$ bit operations per valuation.

Omitting the optional gcd reduction, we can factor $m$ by trial
division in $\widetilde O(m)$ time. Since $r\le\log_2 m$, it takes
$\widetilde O(mL)$ time to find the candidate lists and test all
$O(r\log m)$ levels. Each of the at most $\tau(m^2)-1$ terms in
Section~\ref{sec:trace} costs $\widetilde O(mL)$, giving the stated
bound for the decision.

\section{Parallel decision}\label{sec:parallel}

A circuit can test the prime powers in parallel, but the mixed
orders depend on the results. To fix the wiring in advance, we
reserve slots for the M\"obius sums using Proposition~\ref{prop:work}
and decode each slot number in mixed radix.

\begin{proposition}\label{prop:tc}
For binary input the integer and cyclic tiling decisions belong
to logspace-uniform $\mathsf{TC}^0$, and hence to $\mathsf{NC}$.
\end{proposition}
\begin{proof}
Let $s'$ be the total input length, including the modulus in
the cyclic case. We use logspace-uniform constant-depth threshold
circuits for counting, comparison, iterated addition, division and
iterated multiplication~\cite{HAB}. In particular we can compute
remainders and all prefix sums or products in parallel.

Prefix counts of delimiters locate the entries, which we copy
into $s'$ padded fields with flags indicating the occupied ones.
In the cyclic case we first reduce arbitrary signed entries
modulo $M$, taking representatives in $[0,M)$.
Pairwise comparisons identify the first occurrence of each value
and the minimum. Subtracting this minimum from the retained
entries and counting them gives the normalized set and its size
$m$. We accept a singleton and henceforth consider $m>1$.

Parallel trial division identifies the primes $p\le s'$ dividing
$m$. For each such $p$ we form $p^j$ for $1\le j\le s'+2$.
This range suffices since $m\le s'$, $D<2^{s'+1}$ and a successful
level requires $p^{j-1}\le D$. Counting the powers that divide
$m$ gives $e_p$. Counting ordered pairs of retained entries with
equal remainders modulo $p^j$ gives $V_A(p^j)$, so we can mark
$J_p$ by~\eqref{eq:primeenergy}, using $V_A(1)=m^2$ at level
one. A separate bit records whether every prime dividing $m$
has exactly $e_p$ marks, as required by \textup{(T1)}.

For every integer $2\le p\le s'$ put
\[
 b'_p=\begin{cases}
 1+2e_p & \text{if $p$ is prime and $p\mid m$,}\\
 1 & \text{otherwise,}
 \end{cases}
 \qquad
 U_p=\prod_{2\le i<p}b'_i,\qquad U=\prod_{2\le i\le s'}b'_i .
\]
The numerical bound $U=\tau(m^2)\le 3m/2$ in the proof of
Proposition~\ref{prop:work} depends only on $m$, so the $2s'$ slots
numbered $0,\ldots,2s'-1$ suffice. We retain $1\le t<U$ and
decode slot $t$ at position $p$ by the digit
\[
 \delta_p(t)=\left\lfloor t/U_p\right\rfloor\bmod b'_p .
\]
A zero digit omits $p$. The digits $2i-1$ and $2i$ both select
the $i$th marked exponent in $J_p$ in increasing order, with
ranks given by prefix counts. The odd digit excludes $p$ from
$J$ and the even digit includes it. If a requested mark is
missing, we use the factor $1$ in every product at that position.
Thus all moduli remain positive even on inputs that fail
\textup{(T1)}. When \textup{(T1)} holds, uniqueness of the
mixed-radix expansion gives a bijection from the retained slots
to the pairs $(d,J)$ in~\eqref{eq:integer-test}, since slot $0$
alone would give $d=1$.

In Example~\ref{ex:mixed} we have $b'_2=b'_3=3$ and $U_3=3$.
The slots $4,5,7,8$ all give $d=24$ and contribute,
in order, $V_A(4)$, $-2V_A(8)$, $-3V_A(12)$ and $6V_A(24)$.

In general each retained slot computes $d$, $q=Q_d p_J$ and
$p_J$ by iterated products. Each odd digit contributes a minus
sign, so the parity of the number of odd digits gives the sign
of the term. Pair counts give $V_A(q)$ as before.
At each retained slot we sum the signed terms of all retained
slots with the same $d$, using parallel equality tests to select
the summands. Requiring every such sum to vanish tests
\textup{(T2)} by Lemma~\ref{lem:trace} when \textup{(T1)} holds.
In the cyclic case we also multiply the largest marked power for
each prime dividing $m$, taking a factor of $1$ if there is no
mark, and test whether this product $N_A$ divides $M$. Acceptance
requires the \textup{(T1)} bit and all the applicable tests.

Each trial power is at most $(s')^{s'+2}$. Since $d$, $q$ and
$N_A$ use at most one power of each prime dividing $m$, even
before testing \textup{(T2)} we have
\[
 \max\{d,q,N_A\}\le
 \left(\prod_{p\mid m}p\right)^{s'+2}
 \le m^{s'+2}\le (s')^{s'+2}.
\]
Hence $O(s'\log s')$ bits suffice for these integers. The pair
counts are at most $m^2$, the absolute weights at most $m$, and
each sum has at most $2s'$ terms. There are polynomially many
gates since a fixed number of indices, each bounded by a
polynomial in $s'$, specifies any field, pair, level or slot.
All prefix operations are performed in parallel, and only a
constant number of stages of uniform arithmetic and Boolean
operations are composed. A logspace machine can generate the
wiring by looping over these indices.
\end{proof}

\section{Implementation and computational experiments}\label{sec:experiments}

\subsection{Residue counts in Julia}
The T2Tiling v11 release provides both supplementary archives at
\mbox{\url{https://github.com/qingshu-app/T2Tiling/releases/tag/v11}}.
The first, \code{T2Tiling.zip}, contains the Julia source, tests,
timing protocol and raw measurements for Table~\ref{tab:times}.
Its \code{reproduce.jl} script runs the tests and benchmarks.
With \code{--check}, it verifies the table against the
archived timings and checks the indexing in Proposition~\ref{prop:tc}.

The decision routine in \code{tile.jl} uses only Julia Base.
It works on a copy of the input, reducing the entries modulo $M$
in the cyclic case before sorting and merging repetitions.
After translation and division by the common factor $g$, the
program chooses a search according to the reduced diameter $D/g$.

If $D/g$ fits in a signed machine word, \code{scan\_levels!}
uses \code{Int} arithmetic and visits consecutive powers until
Proposition~\ref{prop:stop} applies. At each level it computes
residues directly, dispensing with the pairs $(\rho,t)$ used
in the bit analysis. For the normalized set $C$ it returns
$V_C(q)=m$ as soon as $q>D/g$, and uses $V_C(1)=m^2$.
For $1<q\le D/g$ it builds a histogram if $q\le 2m$ and otherwise
sorts the residues. For powers of two the histogram uses a bit
mask in place of division.

For larger diameters \code{screened\_levels!} works with
\code{BigInt} entries. It counts trailing zero bits for $p=2$.
For odd $p$ it first tests divisibility by $p$, then doubles the
trial exponent until divisibility fails and locates the valuation
by binary search. Sorting the valuations gives the candidates of
Proposition~\ref{prop:zero}. For each candidate $j$ it computes
the counts at $p^{j-1}$ and, if the stopping rule still permits
level $j$, at $p^j$, using the same histogram and sorting
threshold. At level $j$ the comparison in~\eqref{eq:primeenergy}
precedes the stopping test for higher levels. Both searches
restore the offsets in~\eqref{eq:scale}.

For the mixed tests we compute $V_C(q)$ once per distinct
modulus. Searches for different primes and counts for different
moduli can run in parallel. For a single prime and large $m$,
the machine-word scan can also split a small histogram among
tasks. The routines \code{is\_shift} and \code{shift\_at} implement
the membership and indexing queries of Section~\ref{sec:complement}.

\subsection{Independent checks}\label{sec:checks}
Following the finite-window argument for periodicity~\cite{Newman},
we checked the verdict and the least attainable period using a
directed graph. A state records the
preceding $D$ bits of the indicator of the translation set $T$.
Since $0\in A$, the requirement of a unique representation forces
the next bit at position $t$ to be
$1-\sum_{a\in A\setminus\{0\}}1_T(t-a)$. A negative value ends
the path. Each cycle gives a periodic tiling, and any periodic
tiling gives a closed walk. Since every integer tiling by a finite
set is periodic~\cite{Newman,CM}, a tiling exists exactly when
the graph has a cycle. Its shortest cycle then gives the least
attainable period. Of the $4\,096$ sets
$0\in A\subseteq\{0,\ldots,12\}$, exactly $211$ tiled. For each
set we also checked $S_A$ by direct digit counts and compared
the two level searches.

For $1\le M\le12$ a separate backtracking search covered the
first uncovered residue by disjoint translates. Of the $8\,178$
nonempty subsets, $520$ tiled. In both enumerations, for every
positive answer we counted representations directly and compared
both query routines with the listed complement. The tests also
cover large integers and compare serial and parallel decisions
on large lists.

For $4\,101$ values of $m$, \code{test/slots.jl} assigns each
$p\mid m$ the levels $1,3,\ldots,2e_p-1$ and compares the indexing
of Proposition~\ref{prop:tc} with a direct expansion prime by
prime. The orders, moduli and signed weights agreed for all
$125\,844$ terms.

\subsection{Timings}
Two families illustrate the cost of reaching different stages
of the test. In both, the entries are $mi+r_i$, $0\le i<m$.
For \code{full} the $r_i$ form a random permutation of the
residues modulo $m$, so the set tiles with period $m$.
For \code{random} we choose the $r_i$ independently and uniformly.
Every sampled set in this family failed \textup{(T1)}.

To separate the successful levels we use \code{gaps}, the set of
integers with $k$ base-$900$ digits in $\{0,\ldots,29\}$, allowing
leading zeros. Here $m=30^k$. Since $900=30^2$, these are precisely
the numbers in $[0,900^k)$ whose base-$30$ digits at positions
$1,3,\ldots,2k-1$ are zero, with position $0$ the units digit.
Filling those positions independently gives a tiling modulo
$900^k$. Moreover the mask is $\prod_{i=0}^{k-1}H_{30}(x^{900^i})$,
so~\eqref{eq:scale} applied to each factor gives
$J_p=\{1,3,\ldots,2k-1\}$ for $p=2,3,5$.

To force a failure at \textup{(T2)}, take $6\mid m$ and put
$A=A_0+24\{0,\ldots,m/6-1\}$, where $A_0$ is the first set
in Example~\ref{ex:mixed}. For this family, called \code{bad},
\[
 A(x)=A_0(x)\sum_{i=0}^{m/6-1}x^{24i}
     =A_0(x)\frac{x^{4m}-1}{x^{24}-1}.
\]
For each $p$ the quotient adds the levels
$v_p(24)<j\le v_p(4m)$, precisely $v_p(m)-v_p(6)$ new levels.
Together with $S_{A_0}=\{3,8\}$ this gives \textup{(T1)}.
At a primitive $24$th root the sum has value $m/6$. Hence
$\mathcal R_{24}(A)=18(m/6)^2$ by Lemma~\ref{lem:trace}.

For the last two families we fix $m=60$ and vary $H=2^h$ with
$h\in\{100,500,1000,2000\}$. Put
\[
 A_c=\{0,\ldots,29\}+\{0,cH\},\qquad c\in\{15,1\}.
\]
These are \code{wide+} for $c=15$ and \code{wide-} for $c=1$.
Both have gcd one and $S_{A_c}=\{2,3,5,2H\}$, as follows from
$A_c(x)=H_{30}(x)(1+x^{cH})$. For $c=15$, translating $A_c$
by $30j$, $0\le j<H/2$, partitions $[0,30H)\cap\mathbb Z$.
For $c=1$, the two blocks coincide modulo $H$, giving the pair
count $V_{A_1}(H)=30\cdot 2^2=120$. For $q=2H,3H,6H$ all $60$
residues are distinct, so $V_{A_1}(q)=60$. Hence
$\mathcal R_{6H}(A_1)=180$ by~\eqref{eq:integer-test}.
For both families Table~\ref{tab:times} gives the results for $h=2000$.

\begin{table}[htbp]
\caption{Median decision times in milliseconds on an Apple M4,
Julia 1.13.5. The first two columns of times use sorted input,
the last a permutation. There are $n$ timed calls per mode.}
\label{tab:times}
\centering
\footnotesize
\setlength{\tabcolsep}{6pt}
\renewcommand{\arraystretch}{1.13}
\begin{tabular}{@{}l r c r r r r@{}}
\hline
Family & $m$ & Stage & $n$ & Serial & Auto & Shuffled auto\\
\hline
\texttt{full} & $900$ & ok & 105 & 0.0852 & 0.0901 & 0.0918 \\
\texttt{full} & $27\,000$ & ok & 105 & 1.2771 & 0.6126 & 0.6814 \\
\texttt{full} & $270\,000$ & ok & 15 & 16.7894 & 6.2465 & 7.0040 \\
\texttt{full} & $2\,700\,000$ & ok & 9 & 250.7392 & 93.1041 & 104.6314 \\
\texttt{gaps} & $900$ & ok & 105 & 0.1321 & 0.1045 & 0.1079 \\
\texttt{gaps} & $27\,000$ & ok & 35 & 8.4693 & 2.9604 & 3.0572 \\
\texttt{gaps} & $810\,000$ & ok & 7 & 912.6639 & 340.4223 & 345.9581 \\
\texttt{random} & $27\,000$ & T1 & 105 & 0.1667 & 0.1257 & 0.1953 \\
\texttt{random} & $2\,700\,000$ & T1 & 9 & 13.6908 & 8.4424 & 19.4857 \\
\texttt{bad} & $2\,700\,000$ & T2 & 7 & 258.0427 & 96.9532 & 116.2302 \\
\texttt{wide+} & $60$ & ok & 21 & 0.1570 & 0.1536 & 0.1598 \\
\texttt{wide-} & $60$ & T2 & 21 & 0.1235 & 0.1236 & 0.1249 \\
\hline
\end{tabular}
\end{table}

\begin{samepage}
Table~\ref{tab:times} reports medians for complete calls to
\code{check\_tiling}, including copying, sorting as needed and
merging repetitions. Automatic scheduling used up to four Julia
threads, with one task on the $60$-element sets. On sorted inputs
of size $2\,700\,000$ in automatic mode, the median time was
$8.44$ ms for \code{random}, which failed at \textup{(T1)}, and
$93.10$ ms for \code{full}, which passed both tests.
\par\end{samepage}

For \code{wide+} with $h=2000$ a dense mask would have
$15\cdot 2^{2000}+30$ coefficient positions, yet the median decision
time on sorted input in automatic mode was $0.1536$ ms.
At $p=2$ the zero-class counts begin
$60,30,16,8,4,2$. Only $0$ and $15H$ remain in this class from
level $5$ through level $h$, and only $0$ remains thereafter.
Thus $K_2=\{1,3,4,5,h+1\}$, whereas a consecutive scan reaches
the stopping index only at level $h+1$.

To measure the effect of skipping these levels, we timed the
search for $p=2$ separately in \code{benchmark\_big.jl}.
On the same sorted \code{BigInt} vector with reusable buffers,
the medians of $21$ calls were $0.044$ ms for
\code{screened\_levels!} and $9.51$ ms for \code{scan\_levels!}.
On this input the latter routine recomputes the residues
modulo $2^j$ for $1\le j\le h+1$. The incremental $(\rho,t)$
scan used in Section~\ref{sec:complexity} was not timed.

For the complement computed by the program, \eqref{eq:query}
requires $30\mid t$ and $t\bmod 2H<H$. We alternated between
two multiples of $30$, namely $15(H-2)$ and $15H$. Their residues
modulo $2H$ are $H-30$ and $H$, so the test accepts the first and
rejects the second. The median of $21$ batch averages over
$1\,000$ queries was $0.68$ microseconds per query.

\subsection{Comparison with earlier methods}\label{sec:comparison}

We implemented two other decision procedures in Julia. Both
agreed with \code{check\_tiling} on all $4\,096$ normalized
integer sets of Section~\ref{sec:checks}.

\emph{Window search.}
In the graph of Section~\ref{sec:checks}, based on Newman's
periodicity argument~\cite{Newman}, each state has at most one
successor. We start at the all-zero state and then take unvisited
states in increasing binary order. A table of $2^D$ timestamps
distinguishes a return to the current path from a visit to an
earlier path. We stop at the first cycle, since the decision does
not require a shortest cycle.

\emph{Polynomial division.}
Kolountzakis and Matolcsi~\cite[proof of Theorem~2.1]{KMAlgorithms}
first construct all cyclotomic polynomials of degree at most $D$.
Our variant generates only those needed for \textup{(T1)} and
\textup{(T2)}. For each prime $p\mid m$ it tests $\Phi_{p^j}\mid A$
for successive $j$ with $\deg\Phi_{p^j}=\varphi(p^j)\le D$,
stopping after $e_p$ successes. Once \textup{(T1)} holds, only
the mixed orders $d\in\mathcal T$ remain. Any such order with
$\varphi(d)>D$ gives an immediate rejection.

Since $\Phi_d\mid x^d-1$, we fold $A(x)$ modulo $x^d-1$ into
a dense array of $\min(D+1,d)$ coefficients. Monic long division
of $R_d(x)$ uses only the nonzero terms of
$\Phi_d(x)=\Phi_{d/Q_d}(x^{Q_d})$. Within each call, orders with
the same active primes share a single copy of $\Phi_{d/Q_d}$.
The window table and the dense array each hold at most $2^{26}$
entries, with $32$ bits per timestamp and $64$ per coefficient.

\emph{Measurements.}
For Table~\ref{tab:prior} we ran the methods in one single-threaded
Julia process. Each call included copying and normalizing the same
sorted input. After two warm-up rounds we timed $21$ rounds per
input, randomizing the order of the methods in each round.

\begin{table}[tbp]
\caption{Median serial decision times in milliseconds on an Apple M4
with Julia 1.13.5. Each entry uses $21$ calls on one fixed input.
A dash marks an array exceeding $2^{26}$ entries. The last column times
\code{check\_tiling} with \code{parallel=false}.}
\label{tab:prior}
\centering
\footnotesize
\setlength{\tabcolsep}{6pt}
\renewcommand{\arraystretch}{1.13}
\begin{tabular}{@{}l r r c r r r@{}}
\hline
Input & $m$ & $D$ & Stage & Window & Division & Residues\\
\hline
$A'$ & $6$ & $14$ & ok & 0.0043 & 0.0081 & 0.0043 \\
$E_+$ & $6$ & $26$ & ok & 2.8806 & 0.0132 & 0.0091 \\
$E_-$ & $6$ & $26$ & T2 & 103.6954 & 0.0585 & 0.0295 \\
\texttt{gaps} & $900$ & $26\,129$ & ok & --- & 0.1042 & 0.1243 \\
\texttt{gaps} & $27\,000$ & $23\,516\,129$ & ok & --- & 21.6322 & 8.5898 \\
\texttt{random} & $900$ & $809\,066$ & T1 & --- & 0.8942 & 0.0054 \\
\texttt{random} & $27\,000$ & $728\,990\,651$ & T1 & --- & --- & 0.1746 \\
\texttt{wide+} ($h=12$) & $60$ & $61\,469$ & ok & --- & 0.0998 & 0.0255 \\
\texttt{wide+} ($h=20$) & $60$ & $15\,728\,669$ & ok & --- & 17.1359 & 0.0528 \\
\texttt{wide+} ($h=2000$) & $60$ & $15\cdot2^{2000}+29$ & ok & --- & --- & 0.1599 \\
\hline
\end{tabular}
\end{table}

The first three inputs are $A'$ from Example~\ref{ex:mixed} and
the two sets of diameter $26$
\[
 E_+=\{0,1,2\}+\{0,24\},\qquad E_-=\{0,1,4,5,6,26\}.
\]
The translates of $E_+$ by $0,3,\ldots,21$ partition
$\{0,\ldots,47\}$. Replacing $2$ by $26$ in $A$ of
Example~\ref{ex:mixed} gives $E_-$ and preserves the counts
modulo every divisor of $24$. Thus $\mathcal R_{24}(E_-)=18$.
The window search visited $48$ states for $E_+$ and all $2^{26}$
for $E_-$.

For \code{gaps} at $m=900$, division took less time than residue
counting. At $m=27\,000$ the medians were $21.63$ and $8.59$ ms,
respectively. For \code{wide+}, the test at order $30H$ uses
$15H+30$ coefficients even though $m=60$ throughout. As $h$
increased from $12$ to $20$, the medians rose from $0.0998$ to
$17.1359$ ms for division and from $0.0255$ to $0.0528$ ms for
residue counting.

Both dashes in the division column arise at $p=2$. For the
\code{random} sample with $m=27\,000$ ($e_2=3$), the balance
condition~\eqref{eq:balance} fails at each of the first $26$ levels.
For \code{wide+} at $h=2000$ ($e_2=2$), the factorization in
Section~7.3 gives $J_2=\{1,2001\}$. Both scans would therefore
reach level~$27$. Since $D>2^{27}$ in both cases, the fold would
require $2^{27}$ entries, twice the limit.

The second archive,
\href{https://github.com/qingshu-app/T2Tiling/releases/tag/v11}{\code{T2Tiling-comparison.zip}},
contains \code{benchmark\_prior.jl} and the $441$ individual
timings. The script uses \code{Xoshiro} seed $20261217+100m$
for each \code{random} input. With \code{--check}, it recomputes
the medians and verifies the rows of Table~\ref{tab:prior}.

\section*{Further questions}

Can one decide integer tiling in $\widetilde O(s+mL)$ bit
operations? The factor $\tau(m^2)$ arises from testing the
orders separately. When \textup{(T1)} holds and $N_A=m$, the
candidate complement is $\{0\}$. Proposition~\ref{prop:product}
then replaces all mixed tests by a single comparison $V_A(m)=m$,
even if $m$ has many prime divisors.

In higher dimensions Greenfeld and Tao found tiles with no fully
periodic tiling~\cite{GTperiodic} and proved undecidability for
periodic targets when the dimension is part of the input%
~\cite[Corollary~1.5]{GTundecidable}. For the full lattice
$\mathbb Z^d$, Demaine and Langerman~\cite[Theorem~1.1]{DemaineLangerman}
proved undecidability in every fixed dimension $d\ge3$.

In $\mathbb Z^2$ every finite tile admits a periodic tiling,
which gives decidability~\cite{Bhattacharya}. Greenfeld and
Tao~\cite[Corollary~1.6]{GTstructure} bounded the number of arithmetic
operations in terms of the diameter, with constants depending on
the cardinality. What is the bit complexity of deciding whether
$A$ tiles $\mathbb Z^2$ when $A$ is given as a list of binary
coordinate pairs and $|A|$ is unrestricted?

\section*{Acknowledgements}
Four of us (Wenchuan Hu, Chao Wang, Erxiao Wang, and Fuhai Zhu) were classmates in the Chern Class at Nankai University. Since December 2024, we have held weekly online meetings to study the classification of integer tilings. This paper emerged from those discussions and our collaborative work with Chunlin Li and Jie Wu, graduate students of Erxiao Wang in the ZJNU Tiling Studio. We are grateful to Kedlaya–Kolpakov–Poonen–Rubinstein \cite{kkpr}, whose work directed us to the Bradford–Davenport algorithm \cite{Bradford-Davenport} for obtaining cyclotomic factors via Galois theory, helped us classify rational spherical pentagonal monotiles \cite{llhw}, and inspired us to launch our weekly seminar to test analogous algorithms in the setting of integer tilings.

We used ChatGPT during our analysis of the algorithm and the development of the parallel construction. It also provided assistance with the Julia implementation and computational verification. We bear full responsibility for all mathematical content in this paper.

\setlength{\bigskipamount}{4pt plus 1pt minus 1pt}
\end{document}